\documentclass[12pt,letterpaper]{amsart}
\usepackage[letterpaper,hmargin=1.25in,vmargin=1.5in]{geometry}
\usepackage{latexsym, amssymb, amsmath}
\usepackage{color}
\usepackage{multirow}
\usepackage{array}

\newtheorem{theorem}{Theorem}[section]

\newtheorem{proposition}[theorem]{Proposition}
\newtheorem{claim}[theorem]{Claim}
\newtheorem{example}[theorem]{Example}
\newtheorem{remark}[theorem]{Remark}
\theoremstyle{definition}

\makeatletter
  
  \@addtoreset{equation}{section}
\makeatother

\newcommand{\Ric}{{\rm Ric}}
\newcommand{\grad}{{\rm grad}\,}

\begin{document}

\title[Biharmonic Riemannian submersions from space forms]
{Biharmonic Riemannian submersions from space forms
}

\author{Shun Maeta}
\address{Department of Mathematics, Chiba University, 1-33, Yayoi-cho, Inage-ku, Chiba, 263-8522, Japan.}
\curraddr{}
\email{shun.maeta@faculty.gs.chiba-u.jp}
\subjclass[2020]{58E20, 53C43, 53C12}
\date{}
\dedicatory{}
\keywords{Biharmonic Riemannian submersions; space forms}
\commby{}

\begin{abstract}
In the pioneering paper by Wang and Ou (Math. Z. {\bf 269} (2011), 917-925), it was shown that any biharmonic Riemannian submersion from a three-dimensional Riemannian manifold with constant sectional curvature to a surface is harmonic. Recently, the author and Shito proved the same conclusion for a biharmonic Riemannian submersion with one-dimensional fibers when the target has dimension at least two. 
Therefore, we consider biharmonic Riemannian submersions from $(n+k)$-dimensional space forms with constant curvature $c$ to $n$-dimensional Riemannian manifolds for arbitrary $k$. Locally, there exist examples of non-harmonic biharmonic Riemannian submersions with two-dimensional fibers for any $c$. Globally, when $c<0$ there exists an example, but when $c>0$ we can show that there exist no non-harmonic biharmonic Riemannian submersions. In this paper, we consider the remaining case $c=0$ and show that there exist no non-harmonic biharmonic Riemannian submersions.
\end{abstract}

\maketitle



\section{Introduction}\label{intro}

The study of biharmonic Riemannian submersions is one of the main topics in the theory of biharmonic maps. Biharmonic maps were introduced by Eells and Sampson (cf. page 29 in \cite{ES1965}, see also Eells and Lemaire \cite{EL1983}). 

Early important work on this problem was carried out by Oniciuc \cite{Oniciuc2002}. 
In 2011, in the pioneering paper by Wang and Ou \cite{WO2011}, it was shown that any biharmonic Riemannian submersion from a three-dimensional Riemannian manifold with constant sectional curvature to a surface is harmonic. Wang and Ou also studied biharmonic Riemannian submersions from BCV spaces \cite{WO2024} and product manifolds \cite{WO2025}. For a good survey of the subject, see Ou \cite{Ou2024}.
Recently the author and Shito \cite{MS2025} showed that for $n\geq2$, any biharmonic Riemannian submersion from an $(n+1)$-dimensional Riemannian manifold with constant sectional curvature to an $n$-dimensional Riemannian manifold is harmonic. 

The next problem is therefore to study biharmonic Riemannian submersions $\pi:M^{n+k}\to N^n$ with arbitrary fiber dimension $k\geq1$. 
In the local setting, R. Caddeo proved that the distance from every point of a connected Riemannian manifold $M$ is biharmonic in a sufficiently small punctured normal neighborhood if and only if $M$ is a one-dimensional manifold or a 3-dimensional manifold with constant sectional curvature $c$ (cf. \cite{Caddeo1982}). In particular, Caddeo provided the following local examples for space forms.
Here we remark that a complete, connected Riemannian manifold with constant sectional curvature is called a space form (page 349 in \cite{Lee2018}).

\begin{example}[\cite{Caddeo1982}]\label{Caddeo}
~
\begin{enumerate}
\item[(1)] Case $c>0$. Set $R=\frac{1}{\sqrt{c}}$, $p=(R,0,0,0)$, and 
\[
\mathbb{S}^3_R=
\left\{
(x_0,x_1,x_2,x_3)\in\mathbb{R}^4~|~x_0^2+x_1^2+x_2^2+x_3^2=R^2
\right\}.
\]
The map $\pi:\mathbb{S}^3_R\setminus\{p,-p\}\to(0,\pi R)$ defined by $\pi(x_0,x_1,x_2,x_3)=R\,\arccos
\left(
\frac{x_0}{R}
\right)$ is a non-harmonic biharmonic Riemannian submersion.

\item[(2)]
Case $c=0$.
The map 
$
\pi:\mathbb{E}^3\setminus\{0\}\to(0,\infty)$ 
defined by 
$
\pi(x_1,x_2,x_3)=\sqrt{x_1^2+x_2^2+x_3^2}
$
 is a non-harmonic biharmonic Riemannian submersion.

\item[(3)] Case $c<0$. Set $R=\frac{1}{\sqrt{-c}}$, $p=(R,0,0,0)$, 
\[
L^{1,3}=(\mathbb{R}^{1,3},-dx_0^2+dx_1^2+dx_2^2+dx_3^2),
\]
 and 
\[
\mathbb{H}^3_R=
\left\{
(x_0,x_1,x_2,x_3)\in L^{1,3}~|~-x_0^2+x_1^2+x_2^2+x_3^2=-R^2,~x_0>0
\right\}.
\]
The map $\pi:\mathbb{H}^3_R\setminus\{p\}\to(0,\infty)$ defined by
$\pi(x_0,x_1,x_2,x_3)=R\,{\rm arccosh}
\left(
\frac{x_0}{R}
\right)
$ 
is a non-harmonic biharmonic Riemannian submersion.
\end{enumerate}
\end{example}

Therefore, we now turn to the global case. Let $\pi:(M,g)\to(N,h)$ be a Riemannian submersion from a space form of sectional curvature $c$, and let $\rho:(\tilde M,\rho^* g)\to (M,g)$ be the universal Riemannian covering of $M$. Since $\rho$ is a local isometry, $\pi\circ\rho$ is a Riemannian submersion and 
\[
\tau(\pi\circ\rho)=\tau(\pi)\circ\rho,
\qquad
\tau_2(\pi\circ\rho)=\tau_2(\pi)\circ\rho.
\]
Since $\rho$ is surjective, both harmonicity and biharmonicity of $\pi$ can be checked on $\tilde M$.

For the hyperbolic case, M. Usula \cite{Usula2026} provided a global example.
\begin{example}[\cite{Usula2026}]\label{Usula}
The map 
\[
\pi:(\mathbb H^2,\tfrac{dx^2+dy^2}{y^2})
\longrightarrow
\bigl((0,\infty),\tfrac{dy^2}{y^2}\bigr),
\qquad
\pi(x,y)=y
\]
is a non-harmonic biharmonic Riemannian submersion.
\end{example}

For the spherical case, we can prove the nonexistence of non-harmonic Riemannian submersions.
Let $\pi:\mathbb{S}^{n+k}\to(N,h)$ be a Riemannian submersion. Since $\mathbb{S}^{n+k}$ is compact, by Ehresmann's fibration theorem (see for example Theorem 8.5.10 in \cite{Dundas2018}), $\pi$ can be written as $\pi=p\circ\tilde \pi$, where $\tilde\pi$ is a Riemannian submersion with connected fibers and $p$ is a Riemannian covering. Since $p$ is a local isometry, $\tau(\pi)=dp(\tau(\tilde \pi))$. By Wilking's theorem (Theorem 1 in \cite{Wilking2001}), the fibration $\tilde \pi$ is metrically congruent to a generalized Hopf fibration. Hence $\tilde \pi$ is, in particular, harmonic. Therefore, we have the following proposition.

\begin{proposition}\label{sub}
Any Riemannian submersion from a round sphere is harmonic.
\end{proposition}

Therefore, the remaining problem is the Euclidean case. 
In this paper, we prove the nonexistence of non-harmonic biharmonic Riemannian submersions from a Euclidean space. 

\begin{theorem}\label{main}
Any biharmonic Riemannian submersion from $\mathbb{E}^{n+k}$ to an $n$-dimensional Riemannian manifold is harmonic.
\end{theorem}

The idea is as follows. Since a harmonic Riemannian submersion with connected fibers from the Euclidean space $\mathbb{E}^{n+k}$ to an $n$-dimensional Riemannian manifold is an orthogonal projection up to isometry \cite{GW1997}, to show that a biharmonic submersion is harmonic is equivalent to showing that after passing to the connected-fiber lift a biharmonic submersion is an orthogonal projection up to isometry. An argument with Gromoll-Walschap \cite{GW2001} and Speran\c{c}a-Weil \cite{SW2020} yields that it is enough to consider the map $\varphi:\mathbb{E}^{n+k}\to(\mathbb{R}^n,\bar h)$, $\varphi(u,x)=\exp\left(-\sum_{\alpha=1}^k u_\alpha A_\alpha \right)x$, where $A_\alpha$ is a skew-symmetric matrix. 
By the above argument, the aim is to obtain certain equations for $A_\alpha$. 
This observation leads us to differentiate the biharmonic equation at the origin. Finally, we obtain $A_{\alpha}=0$ for all $\alpha$ and $\varphi(u,x)=x$. It follows that $\varphi$ is harmonic.

Table~\ref{table1} summarizes these results.
\begin{table}[htbp] \centering \caption{Non-harmonic biharmonic Riemannian submersions from space forms.} \label{table1}
\renewcommand{\arraystretch}{1.3}
  \begin{tabular}{|c|
    >{\centering\arraybackslash}m{0.34\linewidth}|
    >{\centering\arraybackslash}m{0.40\linewidth}|}
 \hline 
 Space form & Local case & Global case \\ 
 \hline
 ${\mathbb{S}}^{n+k}$ & Caddeo's example \par (1) of Example \ref{Caddeo} $(n=1,k=2)$. & Nonexistence \par Proposition~\ref{sub}\\ 
 \hline
 ${\mathbb{E}}^{n+k}$ & Caddeo's example \par (2) of Example \ref{Caddeo} $(n=1,k=2)$. & Nonexistence \par Theorem~\ref{main} \\ 
 \hline
 ${\mathbb{H}}^{n+k}$ & Caddeo's example \par (3) of Example \ref{Caddeo} $(n=1,k=2)$.& Usula's example \par Example \ref{Usula} \par $(n=k=1)$. \\ 
 \hline 
 \end{tabular} 
 \end{table}

\section{Preliminaries}\label{preliminaries}
Let $\varphi:\mathbb{E}^{n+k}\to (\mathbb{R}^n,\bar h)$ be a Riemannian submersion from the $(n+k)$-dimensional Euclidean space to an $n$-dimensional Riemannian manifold. We use $g_0$ for the standard Euclidean metric on each Euclidean coordinate space. 

By Jiang's first variational formula \cite{Jiang1986}, $\varphi$ is biharmonic if and only if its bitension field vanishes, that is,
\[
\tau_2(\varphi)
=
\Delta^\varphi\tau(\varphi)
+\sum_{i=1}^{n+k}R^{\bar h}(\tau(\varphi),d\varphi(e_i))d\varphi(e_i)=0,
\]
where $\tau(\varphi)$ is the tension field of $\varphi$. We use the Riemannian curvature convention $R^{\bar h}(X,Y)Z=\nabla^{\bar h}_X\nabla^{\bar h}_YZ-\nabla^{\bar h}_Y\nabla^{\bar h}_XZ-\nabla^{\bar h}_{[X,Y]}Z$, 
where $\nabla^{\bar h}$ is the Levi-Civita connection of $(\mathbb{R}^n,\bar h)$.
The rough Laplacian is defined by 
\[
\Delta^\varphi
=\sum_{i=1}^{n+k}
\left(
\bar\nabla_{e_i}\bar\nabla_{e_i}-\bar\nabla_{\nabla_{e_i}e_i}
\right).
\] 
Here,  $\nabla$ is the Levi-Civita connection of $g_0$, and $\bar \nabla $ is the pullback connection on $\varphi^*T\mathbb{R}^n$ induced by $\nabla^{\bar h}$. 
The frame $\{e_1,\cdots,e_n,e_{n+1},\cdots,e_{n+k}\}$ is a local orthonormal frame on $\mathbb{E}^{n+k}$ adapted to the submersion, with $e_1,\cdots,e_n$ horizontal and $e_{n+1},\cdots,e_{n+k}$ vertical. For the standard coordinate vector fields $\partial_i=\frac{\partial}{\partial y^i}$ on $\mathbb{R}^n$, we set $R^{\bar h}_{ist\ell}=\bar h(R^{\bar h}(\partial_i,\partial_s)\partial_t,\partial_\ell)$.

In the proof, we use Gromoll-Walschap \cite{GW2001} and Speran\c{c}a-Weil's \cite{SW2020} theorem. 

\begin{theorem}[\cite{GW2001}, \cite{SW2020}]\label{GWSW}
Let $\pi:\mathbb{E}^{n+k}\to N^n$ be a metric fibration of Euclidean space with connected fibers. Then
\begin{enumerate}
\item[(1)]
The fiber $F$ over a soul of $N$ is an affine subspace of Euclidean space, which, up to congruence, may be taken to be $F=\mathbb{E}^k\times \{0\}$.
\item[(2)]
The connection difference form $\Omega$ along the normal bundle of $F$ induces a Lie algebra homomorphism $\Omega:\mathbb{E}^k\to\mathfrak{so}(n)$, and $\pi$ is the orbit fibration of the free isometric group action $\psi$ of $\mathbb{E}^k$ on $\mathbb{E}^{n+k}=\mathbb{E}^k\times \mathbb{E}^n$ given by
\[
\psi(v)(u,x)=(u+v,\phi(v)x),\qquad u,v\in\mathbb{E}^k,\qquad x\in \mathbb{E}^n,
\]
where $\phi:\mathbb{E}^k\to SO(n)$ is the representation of $\mathbb{E}^k$ induced by $\Omega$.
\end{enumerate}
\end{theorem}

\section{Proof of Theorem \ref{main}}
In this section, we prove Theorem \ref{main}.

\begin{proof}[Proof of Theorem \ref{main}]
Let $\pi:\mathbb{E}^{n+k}\to(N,h)$ be a biharmonic Riemannian submersion.
Let $\bar p: (\tilde N,\bar p^*h)\to(N,h)$ be the universal Riemannian covering. Then $\pi$ lifts to a Riemannian submersion $\tilde \pi:\mathbb{E}^{n+k}\to(\tilde N,\bar p^*h)$ with connected fibers, and $\pi=\bar p\circ\tilde \pi$ \cite{GW1997}. Since $\bar p$ is a local isometry, we have
\[
\tau(\pi)=d\bar p(\tau(\tilde \pi))
~~\text{and}~~
\tau_2(\pi)=d\bar p(\tau_2(\tilde \pi)),
\]
where the second identity follows from Remark 2.9 of \cite{BO2019}.
Since $d\bar p$ is pointwise injective, $\tilde\pi$ is biharmonic.
If $\tilde\pi$ is harmonic, then $\pi$ is also harmonic.
We may therefore assume that $\pi$ is a biharmonic Riemannian submersion with connected fibers.

In this case, we can use Theorem \ref{GWSW}. Let $\{\bar e_1,\cdots,\bar e_k\}$ be the standard basis of $\mathbb{E}^k$. Set $\phi_\alpha(t)=\phi(t \bar e_\alpha)$ and 
\[
A_\alpha=
\left.
\frac{d}{dt}
\right|_{t=0}
\phi(t\bar e_\alpha)=\phi'_\alpha(0).
\]
By the definition of $\phi$, we have
\[
\phi'_\alpha(t)
=
\phi_\alpha(t)A_\alpha.
\]
Hence $\phi_\alpha(t)=\exp(tA_\alpha)$.
Differentiating $\phi_\alpha(t)^T\phi_\alpha(t)=I_n$ at $t=0$ shows that $A_\alpha$ is skew-symmetric. Moreover, we have
\begin{align*}
\phi_{\alpha}(s)\phi_\beta(t)
&=\phi(s \bar e_\alpha)\phi(t \bar e_\beta)\\
&=\phi(t \bar e_\beta)\phi(s \bar e_\alpha)\\
&=\phi_{\beta}(t)\phi_\alpha(s).
\end{align*}
Differentiating this identity with respect to $s$ and $t$ and evaluating at $(s,t)=(0,0)$ gives 
\begin{equation}\label{commA}
A_\alpha A_\beta=A_\beta A_\alpha.
\end{equation}
For $u\in\mathbb{E}^k$, we can write $u=\sum_{\alpha=1}^ku_\alpha  \bar e_\alpha$.
Hence we obtain
\begin{align*}
\phi(u)
&=\prod_{\alpha=1}^k\phi_\alpha(u_\alpha)\\
&=\prod_{\alpha=1}^k\exp(u_\alpha A_\alpha)\\
&=\exp
\left(
\sum_{\alpha=1}^ku_\alpha A_\alpha
\right).
\end{align*}

Set $\iota:(\mathbb{R}^n,\iota^*h)\to (N,h)$, $\iota(y)=\pi(0,y)$, and $\bar h=\iota^*h$. 
Since 
\[
\psi(-u)(u,x)=(0,\phi(-u)x),
\]
each orbit of $\psi$ meets $\{0\}\times\mathbb{E}^n$ transversely in exactly one point.
Consequently, $\iota$ is a bijective local diffeomorphism and hence a diffeomorphism. 
Since 
\begin{align*}
\pi(u,x)
&=\pi(0,\phi(-u)x)\\
&=\iota(\phi(-u)x),
\end{align*}
we have
\[
(\iota^{-1}\circ \pi)(u,x)=\phi(-u)x
=\exp
\left(
-\sum_{\alpha=1}^ku_\alpha A_\alpha
\right)x.
\]
Set $\varphi=\iota^{-1}\circ \pi$. Since $\iota$ is an isometry, $\varphi$ is also biharmonic.
We obtain
\begin{equation}\label{varphi}
\varphi(u,x)
=\exp
\left(
-\sum_{\alpha=1}^ku_\alpha A_\alpha
\right)x.
\end{equation}
Let $v\in\mathbb{E}^k$ and $w\in\mathbb{E}^n$. Differentiating $\varphi$ at $(0,y)$, we have
\[
d\varphi_{(0,y)}(v,w)=w-\sum_{\alpha=1}^kv_\alpha A_\alpha y.
\]
Fix $p=(0,y)$. Set $\varphi^i=y^i\circ \varphi$, $K_\alpha(y)=A_\alpha y$ and $K=(K_1,K_2,\cdots, K_k)$. $K(y)$ is the $(n\times k)$-matrix whose $\alpha$th column is $K_\alpha(y)=A_\alpha y$. We also regard $K_\alpha$ as the vector field $y\mapsto A_\alpha y$ on $\mathbb{R}^n$.
By the definition of $\varphi$, $\varphi(p)=y$.
We show the following.
\begin{claim}\label{claim1}
We obtain
\begin{equation}\label{20.2}
\left(
\bar h^{ij}(y)
\right)
=
I_n+K(y)K(y)^T
\end{equation}
and
\begin{equation}\label{20.1}
\left(
\bar h_{ij}(y)
\right)
=\left(
I_n+K(y)K(y)^T
\right)^{-1},
\end{equation}
where $K(y)^T$ is the transpose of $K(y)$.
\end{claim}
\begin{proof}
Since $\grad_{g_0}\varphi^i$ is a horizontal vector field, for any horizontal vector $X\in \mathcal{H}_{(u,x)}=(\ker d\varphi_{(u,x)})^\perp$,
\begin{align*}
\bar h(d\varphi_{(u,x)}(\grad_{g_0}\varphi^i),d\varphi_{(u,x)}X)
&=g_0((\grad_{g_0}\varphi^i)_{(u,x)},X)\\
&=d\varphi^i(X)\\
&=dy^i(d\varphi_{(u,x)}(X))\\
&=\bar h((\grad_{\bar h}y^i)_{\varphi(u,x)},d\varphi_{(u,x)}(X)).
\end{align*}
Therefore, we obtain
\begin{equation}\label{17.1}
d\varphi_{(u,x)}(\grad_{g_0}\varphi^i)
=(\grad_{\bar h}y^i)_{\varphi(u,x)}.
\end{equation}
Hence, we have
\begin{align}\label{18.1}
g_0(\grad_{g_0}\varphi^i,\grad_{g_0}\varphi^j)_{(u,x)}
&=\bar h(d\varphi_{(u,x)}(\grad_{g_0}\varphi^i),d\varphi_{(u,x)}(\grad_{g_0}\varphi^j))\\
&=\bar h((\grad_{\bar h}y^i)_{\varphi(u,x)},(\grad_{\bar h}y^j)_{\varphi(u,x)})\notag\\
&=\sum_{s,t}\bar h^{is}(\varphi(u,x))\bar h^{jt}(\varphi(u,x))\bar h_{st}(\varphi(u,x))\notag\\
&=\bar h^{ij}(\varphi(u,x)).\notag
\end{align}
On the other hand, since 
\begin{align*}
\frac{\partial \varphi^i}{\partial u_\alpha}(0,y)&=-(A_\alpha y)^i,\\
\frac{\partial \varphi^i}{\partial x_j}(0,y)&=\delta_{ij},
\end{align*}
we have
\begin{align}\label{19.1}
\grad_{g_0}\varphi^i(p)=
-
\left.\sum_{\alpha=1}^k(A_\alpha y)^i
\left(
\frac{\partial}{\partial u_\alpha}
\right)
\right|_p
+
\left.\left(
\frac{\partial }{\partial x_i}
\right)
\right|_p.
\end{align}
Combining \eqref{18.1} with \eqref{19.1}, we have
\begin{equation}\label{20.3}
\bar h^{ij}(y)=\delta_{ij}+\sum_{\alpha=1}^k(A_\alpha y)^i(A_\alpha y)^j.
\end{equation}
This yields 
\begin{equation*}
\left(
\bar h^{ij}(y)
\right)
=
I_n+K(y)K(y)^T
\end{equation*}
and
\begin{equation*}
\left(
\bar h_{ij}(y)
\right)
=
\left(
I_n+K(y)K(y)^T
\right)^{-1}.
\end{equation*}
\end{proof}
Set 
\[
f(y)=\frac{1}{2}\ln\det
\left(
I_n+K(y)K(y)^T
\right).
\]
Claim \ref{claim1} yields  
\begin{equation}\label{22.1}
\sqrt{\det(\bar h_{ij})}
=\sqrt{\frac{1}{\det(I_n+KK^T)}}=e^{-f}.
\end{equation}
The function $f$ has the following property.
\begin{claim}\label{claim2}
For every $v\in\mathbb{E}^k$ and $y\in\mathbb{R}^n$,
$f(\phi(v)y)=f(y)$.
\end{claim}
\begin{proof}
Since $\det(I_n+K(y)K(y)^T)=\det(I_k+K(y)^TK(y)),$ it is enough to prove $K(\phi(v)y)^TK(\phi(v)y)=K(y)^TK(y)$.  
Since $A_\alpha A_\beta=A_\beta A_\alpha$, we have 
\[
A_\alpha
\left(
\sum_{\gamma=1}^kv_\gamma A_\gamma
\right)
=
\left(
\sum_{\gamma=1}^kv_\gamma A_\gamma
\right) 
A_\alpha.
\]
It follows that 
\begin{align*}
A_\alpha\phi(v)
&=
A_\alpha 
\exp
\left(
\sum_{\gamma=1}^kv_\gamma A_\gamma
\right)\\
&=
\exp
\left(
\sum_{\gamma=1}^kv_\gamma A_\gamma
\right)
A_\alpha 
\\
&=
\phi(v)A_\alpha.
\end{align*}
Thus, we obtain
\begin{align*}
\left(
K(\phi(v)y)^TK(\phi(v)y)
\right)_{\alpha\beta}
&=(A_\alpha \phi(v)y)^T(A_\beta \phi(v)y)\\
&=(A_\alpha y)^T \phi(v)^T\phi(v)(A_\beta y)\\
&=(A_\alpha y)^T (A_\beta y)\\
&=(K(y)^TK(y))_{\alpha\beta}.
\end{align*}
\end{proof}
Set $v=t \bar e_\alpha$ in Claim~\ref{claim2}. 
Differentiating both sides with respect to $t$ at $t=0$ gives
\begin{align*}
0
&=\left.\frac{d}{dt}\right|_{t=0}f(\phi(t\bar e_\alpha)y)\\
&=df_y(A_\alpha y)\\
&=(K_\alpha f)(y).
\end{align*}
By using this, 
\begin{align}\label{28.2}
\grad_{\bar h}f
&=\sum_{i,j}\bar h^{ij} \partial_i f \partial_j\\
&=(I_n+K(y)K(y)^T)\grad_{g_0}f\notag\\
&=\grad_{g_0}f,\notag
\end{align}
where  $\partial_i=\frac{\partial}{\partial y^i}$ and the second equality follows from \eqref{20.2}.

The tension field $\tau(\varphi)=\sum_{i=1}^n\tau(\varphi)^i(u,x)(\partial_i)_{\varphi(u,x)}$ can be written as follows (see, for example, \cite{Urakawa1993}).
\[
\tau(\varphi)^i(u,x)
=\Delta_{g_0}\varphi^i(u,x)
+
\sum_{j,\ell}\Gamma_{j\ell}^i(\varphi(u,x))g_{0}(\grad_{g_0}\varphi^j,\grad_{g_0}\varphi^\ell),
\] 
where $\Gamma_{j\ell}^i$ is the Christoffel symbol of $\bar h$.
We have
\begin{align*}
\sum_{j,\ell}\Gamma_{j\ell}^i(\varphi(u,x))
&g_{0}(\grad_{g_0}\varphi^j,\grad_{g_0}\varphi^\ell)\\
&=
\sum_{j,\ell}\Gamma_{j\ell}^i(\varphi(u,x))\bar h(d\varphi_{(u,x)}(\grad_{g_0}\varphi^j),d\varphi_{(u,x)}(\grad_{g_0}\varphi^\ell))\\
&=
\sum_{j,\ell}\Gamma_{j\ell}^i(\varphi(u,x))\bar h(\grad_{\bar h}y^j,\grad_{\bar h}y^\ell)\\
&=
\sum_{j,\ell}\Gamma_{j\ell}^i(\varphi(u,x))\bar h^{j\ell}(\varphi(u,x))\\
&=-(\Delta_{\bar h}y^i)(\varphi(u,x)),
\end{align*}
where the second equality follows from \eqref{17.1} and the last equality follows from the definition of the Laplacian $\Delta_{\bar h}$ of $\bar h$.
Hence,
\begin{equation}\label{36.2}
\tau(\varphi)^i=\Delta_{g_0}\varphi^i-(\Delta_{\bar h}y^i)\circ\varphi.
\end{equation}

Since 
\begin{align*}
\frac{\partial \varphi}{\partial u_\alpha}(u,x)
&=\frac{\partial}{\partial u_\alpha}
\left(
\exp
\left(
-\sum_{\beta}u_\beta A_\beta 
\right)x
\right)\\
&=-A_\alpha \varphi(u,x),
\end{align*}
one has
\begin{equation}\label{30.1}
\Delta_{g_0}\varphi^i=\sum_{\alpha}(A_\alpha A_\alpha\varphi)^i.
\end{equation}
By \eqref{22.1}, 
\begin{align}\label{31.1}
\Delta_{\bar h}y^i
&=\frac{1}{\sqrt{\det(\bar h)}}\sum_{j,\ell}\partial_j
\left\{
\sqrt{\det(\bar h)}\bar h^{j\ell}\frac{\partial }{\partial y^\ell}y^i
\right\}\\
&=e^f\sum_{j}\partial_j (e^{-f}\bar h^{ji})\notag\\
&=\sum_{j}
\left(
\partial_j\bar h^{ji}-\bar h^{ji} \partial_j f
\right).\notag
\end{align}

Set $K_\alpha(y)=(K_\alpha^1(y),K_{\alpha}^2(y),\cdots,K_\alpha^n(y))^T$.
Then we have
\[
K_\alpha^\beta(y)=\sum_\gamma(A_\alpha)_{\beta\gamma}y^\gamma.
\]
Hence, one has
\begin{align*}
\sum_\gamma \partial_\gamma K_\alpha^\gamma(y)
&=\sum_{\gamma,\beta}\partial_\gamma((A_\alpha)_{\gamma\beta}y^\beta)\\
&=\sum_{\gamma}(A_\alpha)_{\gamma\gamma}=0,
\end{align*}
where we used the skew-symmetry of $A_\alpha$.
By using this, we obtain
\begin{align}\label{34.1}
\sum_j \partial_j\bar h^{ji}
&=\sum_j\partial_j
\left
(\delta_{ji}+\sum_{\alpha}K_\alpha^j(y)K_\alpha^i(y)
\right)\\
&=\sum_{j,\alpha}K_\alpha^j(y)\partial_jK_{\alpha}^i\notag\\
&=\sum_{\ell,j,\alpha}(A_\alpha)_{j\ell}y^\ell(A_\alpha)_{ij}\notag\\
&=\sum_{\alpha}(A^2_\alpha y)^i,\notag
\end{align}
where the first equality follows from \eqref{20.3}.
Substituting \eqref{34.1} into \eqref{31.1}, we have
\begin{equation}\label{35.2}
\Delta_{\bar h}y^i
=
\sum_{\alpha} (A_\alpha^2y)^i
-\sum_{j}\bar h^{ij}\partial _j f.
\end{equation}
Combining \eqref{36.2}, \eqref{30.1}, and \eqref{35.2}, we obtain
\[
\tau(\varphi)^i=
\Big(
\sum_{j}\bar h^{ij}\partial_jf
\Big)
\circ \varphi.
\]
Hence the tension field can be written as 
\begin{equation}\label{38.1}
\tau(\varphi)=
(\grad_{g_0} f)\circ \varphi,
\end{equation}
where we used \eqref{28.2}.
In the following we calculate the bitension field $\tau_2(\varphi)$. We use the notation of Section \ref{preliminaries}. 
Since $d\varphi(e_i)=0$ for $i=n+1,\cdots,n+k$
and
 \[
 \grad_{g_0}f\circ\varphi=\tau(\varphi)
=-\sum_{i=n+1}^{n+k}d\varphi(\nabla_{e_i}e_i),
\] 
we obtain
\begin{align*}
\Delta^\varphi\tau(\varphi)
&=
\left\{
{\rm tr}_{\bar h}(\nabla^{\bar h})^2\grad_{g_0} f
+ \nabla^{\bar h}_{\grad_{g_0} f}\grad_{g_0} f
\right\}
\circ\varphi,
\end{align*}
where ${\rm tr}_{\bar h}(\nabla^{\bar h})^2$ denotes the rough Laplacian on vector fields on $(\mathbb{R}^n,\bar h)$.
Therefore, the bitension field is 
\begin{align*}
\tau_2(\varphi)
&=
\Big\{
{\rm tr}_{\bar h}(\nabla^{\bar h})^2
\grad_{g_0} f
+\nabla^{\bar h}_{\grad_{g_0} f}\grad_{g_0} f
+\Ric^{\bar h}(\grad_{g_0}f)
\Big\}\circ\varphi.\notag
\end{align*}
By
\[
\nabla^{\bar h}_{\grad_{\bar h}f}\grad_{\bar h}f
=\frac{1}{2}\grad_{\bar h}|\grad_{\bar h}f|^2
\]
and the Ricci identity (see Lemma 1.36 in \cite{CLN06}), the bitension field is 
\begin{align*}
\tau_2(\varphi)
=
\Big\{
\grad_{\bar h}\Delta_{\bar h} f
+\frac{1}{2}\grad_{\bar h}|\grad_{\bar h}f|^2
+2\Ric^{\bar h}(\grad_{\bar h}f)
\Big\}
\circ\varphi.
\end{align*}
By the definition of $\Delta_{\bar h}$, \eqref{22.1}, and \eqref{28.2}, 
\[
\Delta_{\bar h}f=\Delta_{g_0}f-|\grad_{g_0}f|^2.
\]
Hence, we have
\begin{align}\label{44.1}
\tau_2(\varphi)
=
\Big\{
\grad_{\bar h}
\left(
\Delta_{g_0}f-\frac{1}{2}|\grad_{g_0}f|^2
\right)
+2\Ric^{\bar h}(\grad_{\bar h}f)
\Big\}
\circ\varphi.
\end{align}
Set 
\[
F=\Delta_{g_0}f-\frac{1}{2}|\grad_{g_0}f|^2.
\]
When taking derivatives with respect to $y$, we regard the components of $\tau_2(\varphi)$ as functions of $y$ by restricting them to $(u,x)=(0,y)$. We obtain
\begin{align}\label{72.1}
\partial_\ell\tau_2(\varphi)^i
&=
\sum_{j}\partial_\ell
\Big\{
\bar h^{ij}\partial_jF+
\sum_{s}2\bar h^{is}\partial_jf{\Ric^{\bar h}}_{js}
\Big\}\\
&=
\sum_{j}
\left\{\partial_\ell\bar h^{ij}\partial_jF+\bar h^{ij}\partial_\ell\partial_jF\right\}\notag\\
&\quad+\sum_{j,s}
\Big\{
2\partial_\ell\bar h^{is}\partial_jf{\Ric^{\bar h}}_{js}
+2\bar h^{is}\partial_\ell\partial_jf{\Ric^{\bar h}}_{js}\notag\\
&\qquad\qquad+2\bar h^{is}\partial_jf\partial_\ell{\Ric^{\bar h}}_{js}
\Big\}.\notag
\end{align}
In the following we show $A_\alpha=0$ for all $\alpha$ by considering $\partial_\ell\tau_2(\varphi)^i$ at the origin.

Set $P(y)=K(y)K(y)^T$. Differentiating 
$\sum_{\ell}{\bar h}_{i\ell}{\bar h}^{\ell j}=\delta_{ij}$, we have
\begin{align}\label{45.1}
\sum_{\ell} 
(\partial_s{\bar h}_{i\ell}{\bar h}^{\ell j}+{\bar h}_{i\ell}\partial_s{\bar h}^{\ell j})=0
\end{align}
and
\begin{align}\label{45.2}
\sum_{\ell} 
\left(
\partial_t\partial_s{\bar h}_{i\ell}{\bar h}^{\ell j}
+
\partial_s{\bar h}_{i\ell}\partial_t{\bar h}^{\ell j}
+\partial_t{\bar h}_{i\ell}\partial_s{\bar h}^{\ell j}
+{\bar h}_{i\ell}\partial_t\partial_s{\bar h}^{\ell j}
\right)
=0.
\end{align}
By \eqref{20.3}, we have $\bar h^{ij}(0)=\delta_{ij}$ and $\partial_s\bar h^{ij}(0)=0$. Hence, \eqref{45.1} yields 
\[
\partial_{s}\bar h_{ij}(0)=0.
\]
By the definition of $P$ and $K$, we have
\begin{align}\label{48.3}
\partial_s P_{ij}(y)=\sum_{\alpha,u}
\left(
(A_\alpha)_{is}(A_\alpha)_{ju}y^u+(A_\alpha)_{iu}y^u(A_\alpha)_{js}
\right)
\end{align}
and
\begin{align}\label{48.2}
\partial_t\partial_s P_{ij}(y)=\sum_{\alpha}
\left(
(A_\alpha)_{is}(A_\alpha)_{jt}+(A_\alpha)_{it}(A_\alpha)_{js}
\right).
\end{align}
By \eqref{20.3}, we have
\[
\partial_t\partial_s{\bar h}^{ij}(0)
=
\sum_{\alpha}\left(
(A_\alpha)_{is}(A_\alpha)_{jt}+(A_\alpha)_{it}(A_\alpha)_{js}
\right).
\]
Combining this with \eqref{45.2}, we obtain
\begin{equation}\label{48.1}
\partial_t\partial_s{\bar h}_{ij}(0)
=
-\sum_{\alpha}\left(
(A_\alpha)_{is}(A_\alpha)_{jt}+(A_\alpha)_{it}(A_\alpha)_{js}
\right).
\end{equation}
Hence a straightforward computation shows that 
\[
\Gamma_{ij}^\ell(0)=0
\]
and 
\begin{align}\label{50.1}
\partial_{s}\Gamma_{ij}^\ell(0)
=-\sum_{\alpha}
\left(
(A_\alpha)_{\ell i}(A_\alpha)_{js}+(A_\alpha)_{is}(A_\alpha)_{\ell j}
\right).
\end{align}
Set 
\[
Q=(Q_{ij})=\sum_{\alpha}(A_\alpha)(A_\alpha)^T.
\]
We remark that $Q_{ij}=Q_{ji}$. Then, \eqref{50.1} yields
\[
\sum_{s}\partial_{s}\Gamma_{ij}^s(0)
=2Q_{ij}
\]
and
\[
\sum_{j}\partial_{s}\Gamma_{ij}^j(0)
=-Q_{is}.
\]

Hence, the Ricci tensor at the origin can be written as
\begin{align}\label{52.1}
\Ric^{\bar h}_{st}(0)
&=\sum_{i,\ell}\bar h^{i\ell}(0)R^{\bar h}_{ist\ell}(0)\\
&=\sum_{i,\ell}\bar h^{i\ell}(0)
\left(
\partial_i\Gamma_{st}^\ell(0)
-\partial_s\Gamma_{it}^\ell(0)
+\sum_{u}(\Gamma_{iu}^\ell(0)
\Gamma_{st}^u(0)
-\Gamma_{su}^\ell(0)
\Gamma_{it}^u(0))
\right)\notag\\
&=3Q_{st}.\notag
\end{align}
Differentiating $f$ with respect to $y^s$ gives 
\begin{align*}
\partial_s f(y)
=\frac{1}{2}{\rm tr}
\left(
(I_n+P(y))^{-1}\partial_sP(y)
\right).
\end{align*}
Hence, one has
\begin{equation}\label{54.2}
\partial_s f(0)
=0.
\end{equation}
Differentiating once more, with respect to $y^t$, yields
\begin{align}\label{54.1}
\partial_t & \partial_s 
 f(y)\\
&=\frac{1}{2}
{\rm tr}\left\{
-(I_n+P(y))^{-1}\partial_tP(y) (I_n+P(y))^{-1}\partial_sP(y)\right.\notag\\
&\qquad\qquad\left.+(I_n+P(y))^{-1}\partial_t\partial_sP(y)
\right\}\notag\\
&=\frac{1}{2}
\left\{
-\sum_{a,a_1,a_2,a_3}
\bigl[(I_n+P(y))^{-1}\bigr]_{aa_1}
\left(
\partial_tP(y)
\right)_{a_1a_2}
\bigl[(I_n+P(y))^{-1}\bigr]_{a_2a_3}
\left(
\partial_sP(y)
\right)_{a_3a}
\right.\notag\\
&\qquad\qquad\left.
+\sum_{a,a_1}\bigl[(I_n+P(y))^{-1}\bigr]_{aa_1}
\left(
\partial_t\partial_sP(y)
\right)_{a_1a}
\right\}.\notag
\end{align}
Hence one has
\begin{align}\label{55.1}
\partial_t\partial_s 
 f(0)
 =\sum_{a,\alpha}(A_\alpha)_{as}(A_\alpha)_{at}=Q_{st},
\end{align}
where we used \eqref{48.2}.
Moreover, \eqref{54.1} yields 
\begin{align*}
\Delta_{g_0} f(y)
&=\sum_{s}\partial_s \partial_s 
 f(y)\\
& =\frac{1}{2}
{\rm tr}
\Big\{
 -\sum_{s} (I_n+P(y))^{-1}\partial_sP(y)(I_n+P(y))^{-1}\partial_sP(y)\\
&\qquad\qquad\qquad +2(I_n+P(y))^{-1}Q
 \Big\},
\end{align*}
where the last equality follows from \eqref{48.2}.
Differentiating with respect to $y^t$ gives
\begin{align*}
\partial_t\Delta_{g_0}f
&={\rm tr}
\left(
\partial_t(I_n+P(y))^{-1}Q
\right)\\
&-
\frac{1}{2}\sum_{s}{\rm tr}
\left\{
\partial_t(I_n+P(y))^{-1}
\left(
\partial_sP(y)
\right)
(I_n+P(y))^{-1}
\partial_sP(y)\right.\\
&\qquad\qquad+
(I_n+P(y))^{-1}
\partial_t\partial_sP(y)
(I_n+P(y))^{-1}
\partial_sP(y)\\
&\qquad\qquad+
(I_n+P(y))^{-1}
\partial_sP(y)
\partial_t(I_n+P(y))^{-1}
\partial_sP(y)\\
&\qquad\qquad
\left.+
(I_n+P(y))^{-1}
\partial_sP(y)
(I_n+P(y))^{-1}
\partial_t\partial_sP(y)
\right\}.
\end{align*}
Since $\partial_sP(0)=0$ and 
\[
\partial_t\partial_s(I_{n}+P(y))^{-1}=-\partial_t\partial_sP(y)
\] 
at $y=0$, we obtain
\begin{align}\label{65.1}
\partial_u\partial_t\Delta_{g_0}f(0)
&=
-{\rm tr}
\Big(
\partial_u\partial_tP(0)Q
\Big)\\
&\quad-\frac{1}{2}\sum_s
{\rm tr}
\Big(
\partial_t\partial_sP(0)\partial_u\partial_sP(0)
+\partial_u\partial_sP(0)\partial_t\partial_sP(0)
\Big).\notag
\end{align}
The first term of \eqref{65.1} can be written as
\begin{align}\label{65.2}
-{\rm tr}
\Big(
\partial_u\partial_tP(0)Q
\Big)
&=
-
\sum_{\alpha,a,b}\left\{
\left(
(A_\alpha)_{au}(A_\alpha)_{bt}+(A_\alpha)_{at}(A_\alpha)_{bu}
\right)
\right\}
Q_{ab}\\
&=-2\sum_{\alpha,a,b}(A_\alpha)_{au}(A_\alpha)_{bt}Q_{ab},\notag
\end{align}
where the first equality follows from \eqref{48.2}. 
Here we obtain the following.
\begin{claim}\label{claimAP}
For each $\alpha$,
\begin{align*}
A_\alpha Q=QA_\alpha.
\end{align*}
\end{claim}
\begin{proof}
We obtain
\begin{align*}
\sum_{b}(A_\alpha)_{ab}Q_{bd}
&=\sum_{\beta,b,i}(A_\alpha)_{ab}(A_\beta)_{bi}(A_\beta)_{di}\\
&=\sum_{\beta,b,i}(A_\beta)_{ab}(A_\alpha)_{bi}(A_\beta)_{di}\\
&=\sum_{\beta,b,i}(A_\beta)_{ab}(A_\beta)_{bi}(A_\alpha)_{di}\\
&=\sum_{\beta,b,i}(A_\beta)_{ab}(A_\beta)_{ib}(A_\alpha)_{id}\\
&=\sum_{i}Q_{ai}(A_\alpha)_{id},
\end{align*}
where the second and the third equalities follow from $A_\alpha A_\beta=A_\beta A_\alpha$. 
\end{proof}
By Claim~\ref{claimAP}, we rewrite \eqref{65.2} as
\begin{align}\label{67.1}
-{\rm tr}
\Big(
\partial_u\partial_tP(0)Q
\Big)
&=-2\sum_{\alpha,a,b}(A_\alpha)_{au}Q_{bt}(A_\alpha)_{ab}\\
&=-2\sum_{\alpha,a,b}Q_{bt}(A_\alpha)_{au}(A_\alpha)_{ab}\notag\\
&=-2\sum_{\alpha,a,b}Q_{bt}(A_\alpha)_{ua}(A_\alpha)_{ba}\notag\\
&=-2\sum_{b}Q_{bt}Q_{bu}.\notag
\end{align}
We consider the second term of \eqref{65.1}. 
\begin{align}\label{68.1}
-\frac{1}{2}&
\sum_s{\rm tr}
\Big(
\partial_t\partial_sP(0)\partial_u\partial_sP(0)
+\partial_u\partial_sP(0)\partial_t\partial_sP(0)
\Big)\\
&=
-\sum_s{\rm tr}
\Big(
\partial_t\partial_sP(0)\partial_u\partial_sP(0)
\Big)\notag\\
&=
-
\sum_{i,j,s}
\left(
\sum_{\alpha}
\{
(A_\alpha)_{it}(A_\alpha)_{js}+(A_\alpha)_{is}(A_\alpha)_{jt}
\}
\right)
\left(
\sum_{\beta}\{
(A_\beta)_{iu}(A_\beta)_{js}+(A_\beta)_{is}(A_\beta)_{ju}
\}
\right)\notag\\
&=-2
\sum_{\alpha,\beta,i,j,s}
\{
(A_\alpha)_{it}(A_\alpha)_{js}(A_\beta)_{ju}(A_\beta)_{is}
+
(A_\alpha)_{it}(A_\alpha)_{js}(A_\beta)_{js}(A_\beta)_{iu}
\}.\notag
\end{align}
We consider the first term of \eqref{68.1}. The equation \eqref{commA} gives
\begin{align*}
\sum_{\alpha,\beta,i,j,s}&(A_\alpha)_{it}(A_\alpha)_{js}(A_\beta)_{ju}(A_\beta)_{is}\\
&=
\sum_{\alpha,\beta,i,j,s}(A_\alpha)_{it}(A_\beta)_{is}(A_\alpha)_{js}(A_\beta)_{ju}\\
&=
\sum_{\alpha,\beta,i,j,s}(A_\alpha)_{ti}(A_\beta)_{is}(A_\alpha)_{sj}(A_\beta)_{ju}\\
&=
\sum_{\alpha,\beta,i,j,s}(A_\alpha)_{ti}(A_\alpha)_{is}(A_\beta)_{sj}(A_\beta)_{ju}\\
&=
\sum_{\alpha,\beta,i,j,s}(A_\alpha)_{ti}(A_\alpha)_{si}(A_\beta)_{sj}(A_\beta)_{uj}\\
&=
\sum_sQ_{ts}Q_{su},
\end{align*}
where the third equality follows from $A_\alpha A_\beta=A_\beta A_\alpha$.
Combining this identity with \eqref{65.1}, \eqref{67.1}, and \eqref{68.1} gives
\begin{align}\label{70.1}
\partial_u\partial_t\Delta_{g_0}f(0)
&=
-4\sum_{s}Q_{ts}Q_{su}
-2
\sum_{\alpha,\beta,i,j,s}
(A_\alpha)_{it}(A_\alpha)_{js}(A_\beta)_{js}(A_\beta)_{iu}.
\end{align}
Hence, we obtain
\begin{align}\label{73.1}
\partial_\ell\partial_j F(0)
&=
\partial_\ell\partial_j\Delta_{g_0}f(0)
-\sum_{i}\partial_\ell\partial_j\partial_i f(0)\partial_if(0)
-\sum_i\partial_j\partial_if(0)\partial_\ell\partial_if(0)\\
&=
-5\sum_{s}Q_{js}Q_{s\ell}
-2\sum_{\alpha,\beta,t,s,u}(A_\alpha)_{tj}(A_\alpha)_{us}(A_\beta)_{us}(A_\beta)_{t\ell},\notag
\end{align}
where we used \eqref{54.2} and \eqref{55.1}.
Combining \eqref{72.1}, $\partial_\ell\bar h^{ij}(0)=0$, \eqref{54.1}, \eqref{73.1}, \eqref{55.1}, \eqref{52.1}, and \eqref{54.2}, we obtain
\begin{align}\label{forremark}
\partial_\ell\tau_2(\varphi)^i(0)
=
\sum_{s}Q_{is}Q_{s\ell}
-2\sum_{\alpha,\beta,t,s,u}(A_\alpha)_{ti}(A_\alpha)_{us}(A_\beta)_{us}(A_\beta)_{t\ell}.
\end{align}
Therefore, we have
\begin{align}\label{75.1}
\sum_{s}Q_{is}Q_{s\ell}
-2\sum_{\alpha,\beta,t,s,u}(A_\alpha)_{ti}(A_\alpha)_{us}(A_\beta)_{us}(A_\beta)_{t\ell}=0.
\end{align}

Since $A_\alpha A_\beta=A_\beta A_\alpha$ and $A_\alpha$ and $A_\beta$ are skew-symmetric, we can use the following transformation (see for example page 292 in \cite{Gantmacher1959}). 
For some $m\geq0$, there exists an orthogonal matrix $U$ such that the following block form holds for every $\gamma=1,2,\cdots, k$,  
\begin{align*}
U^{-1}A_\gamma U
=
\begin{pmatrix}
0 & A_{\gamma1} & & &  &  &  & & & \\ 
-A_{\gamma1} & 0 & & &  &  &  & & & \\
 & & 0 & A_{\gamma2} &  &  &  & & & \\
 & & -A_{\gamma2}& 0 &  &  &  & & & \\
 & & & & \ddots &  &  & & & \\
   & & & &  & 0 & A_{\gamma m} & & & \\
   & & & &  & -A_{\gamma m} & 0 & & & \\
   & & & &  &  &  & 0 & & \\
   & & & &  &  &  &  & \ddots & \\
   & & & &  &  &  &  &  & 0\\
\end{pmatrix}.
\end{align*}
Equation \eqref{75.1} is invariant under a simultaneous orthogonal change of basis.
 We now use $A_\alpha$ and $Q$ for the matrices in this common orthonormal basis. If $m=0$, then all $A_\alpha$ vanish. Otherwise, fix $1\leq q\leq m$ and take $i=\ell=2q-1$ in \eqref{75.1}.
Then we have 
\[
(A_\alpha)_{2q,2q-1}=-A_{\alpha q},
\]
\[
(A_\alpha)_{2q-1,2q}=A_{\alpha q}.
\]
Hence we obtain
\begin{equation}\label{78.1}
\sum_{s}Q_{2q-1,s}Q_{s,2q-1}=
\left(
\sum_{\alpha}A_{\alpha q}^2
\right)^2.
\end{equation}
We also have
\begin{align}\label{79.1}
-2\sum_{\alpha,\beta,t,s,u}
&(A_\alpha)_{t,2q-1}(A_\alpha)_{us}(A_\beta)_{us}(A_\beta)_{t,2q-1}\\
&=-2\sum_{\alpha,\beta,s,u}
(A_\alpha)_{2q,2q-1}(A_\alpha)_{us}(A_\beta)_{us}(A_\beta)_{2q,2q-1}\notag\\
&=-4\sum_{\alpha,\beta,r}
A_{\alpha q}A_{\alpha r}A_{\beta r}A_{\beta q}\notag\\
&=-4
\sum_{r}
\left(
\sum_{\alpha}A_{\alpha q}A_{\alpha r}
\right)^2.\notag
\end{align}
Substituting \eqref{78.1} and \eqref{79.1} into \eqref{75.1}, we have
\begin{align*}
0
&=
\left(
\sum_{\alpha}A_{\alpha q}^2
\right)^2
-4
\sum_{r}
\left(
\sum_{\alpha}A_{\alpha q}A_{\alpha r}
\right)^2\\
&=
-3\left(
\sum_{\alpha}A_{\alpha q}^2
\right)^2
-4
\sum_{r\neq q}
\left(
\sum_{\alpha }A_{\alpha q}A_{\alpha r}
\right)^2.
\end{align*}
Hence, we obtain $A_{\alpha}=0$ for all $\alpha$. Therefore, 
$
\varphi(u,x)=x
$
is harmonic and $\pi$ is also harmonic.
\end{proof}

\begin{remark}
The same argument provides the same conclusion for $\lambda$-biharmonic Riemannian submersions for $\lambda\geq0$. The necessary and sufficient condition for $\pi$ to be $\lambda$-biharmonic is as follows (cf. \cite{Eliasson1974}, see also \cite{LM2008}).
\[
\tau_2(\pi)-\lambda \tau(\pi)=0,
\]
for $\lambda\in\mathbb{R}$.

Using \eqref{forremark}, \eqref{38.1}, and \eqref{55.1}, we obtain 
\begin{align*}
0
&=\partial_\ell\tau_2(\varphi)^i(0)-\lambda\partial_\ell\tau(\varphi)^i(0)\\
&=
\sum_{s}Q_{is}Q_{s\ell}
-2\sum_{\alpha,\beta,t,s,u}(A_\alpha)_{ti}(A_\alpha)_{us}(A_\beta)_{us}(A_\beta)_{t\ell}
-\lambda Q_{i\ell}.
\end{align*}
Hence one has
\begin{align*}
-3\left(
\sum_{\alpha}A_{\alpha q}^2
\right)^2
-4
\sum_{r\neq q}
\left(
\sum_{\alpha }A_{\alpha q}A_{\alpha r}
\right)^2
-\lambda
\sum_{\alpha} A_{\alpha q}^2
=0.
\end{align*}
If $\lambda\geq0$, then $A_\alpha=0$ for all $\alpha$ and $\pi$ is harmonic. 

Therefore, for $\lambda\geq0$, any $\lambda$-biharmonic Riemannian submersion from the Euclidean space $\mathbb{E}^{n+k}$ to an $n$-dimensional Riemannian manifold is harmonic.
\end{remark}

\subsection*{Declaration}
The author used ChatGPT (versions 6 and 6.2) to check the manuscript for grammatical and typographical errors and to investigate whether Caddeo's examples were the earliest published examples of non-harmonic biharmonic Riemannian submersions from open subsets of space forms.

\end{document}